\documentclass[11pt]{article}
\usepackage{amsthm, amsmath, amssymb, amsfonts, url, booktabs, tikz, setspace, fancyhdr, bm}
\usepackage{hyperref}
\usepackage{geometry}
\usepackage{hyperref, enumerate}
\usepackage[shortlabels]{enumitem}
\usepackage[babel]{microtype}
\usepackage[english]{babel}
\usepackage[capitalise]{cleveref}
\usepackage{comment}
\usepackage{bbm}
\usepackage{csquotes}
\usepackage{mathabx}
\usepackage{tikz}
\usepackage{graphicx}
\usepackage{float}
\usepackage{amsmath}

\counterwithin{figure}{section}

\newtheorem{theorem}{Theorem}[section]

\newtheorem{claim}[theorem]{Claim}

\theoremstyle{definition}

\newtheorem*{defn-non}{Definition}

\newlist{Case}{enumerate}{2}
\setlist[Case, 1]{%
    label           =   {\bfseries Case \arabic*.},
    labelindent=1em ,labelwidth=0.4cm, labelsep*=1em, leftmargin =!
}
\setlist[Case, 2]{%
    label           =   {\bfseries Subcase \arabic{Casei}.\arabic*.},
    labelindent=-1em ,labelwidth=1.0cm, labelsep*=1em, leftmargin =!
}

\usepackage{todonotes}

\title{A subpolynomial bound for the odd-Ramsey numbers of cliques}
\author{
Yixuan Zhang\thanks{School of Mathematical Sciences, Capital Normal University, Beijing, China. Emails:  2240501023@cnu.edu.cn. }
}

\begin{document}
\maketitle
\begin{abstract}
In the clique case of Alon's edge-coloring problem, one asks for the least number of
colors needed to color the edges of $K_n$ so that every copy of $K_p$ has a color appearing on an
odd number of its edges. For every fixed integer $p\ge4$, we construct such a coloring with at
most $\exp\bigl(O_p((\log n)^{\frac{p-1}{p}})\bigr)$ colors. This extends the subpolynomial bounds known for $K_4$, $K_5$, and $K_8$ to every fixed $K_p$ with $p\ge 4$ and $\binom{p}{2}$ even.
\end{abstract}

\section{Introduction}

For a given integer $d\ge0$, Kleitman~\cite{1966Kleitman} determined the
maximum size of a family of subsets of $[n]$ in which any two members
differ in at most $d$ elements. For related results on families of fixed diameter and
on Hamming spaces, see~\cite{2017CPCFrankl,2023GaoLiuXu,2020Huang,2017JCTAHamming}.
Such bounds have applications in coding theory~\cite{2017COdingadversarial,2018CoolingCode},
in the study of neighborly boxes~\cite{2022neighbor,2023Kneighborly},
and in work on Ramsey numbers for sparse graphs~\cite{2003CPCSudakov}.

For a family of graphs on $[n]$, one can similarly impose conditions on the
symmetric difference $E(G)\triangle E(G')$ for distinct members $G,G'$~\cite{2012JEMSDavidEllis,2021YufeiZhao,2023SIAMAlon}.
Alon~\cite{2023AlonCodes} studied the case of a single forbidden graph.
For a fixed graph $H$ with at least one edge, an $H$-code is a family in
which no two distinct members have edge sets whose symmetric difference is
the edge set of a copy of $H$. Write $d_H(n)$ for the maximum fraction of
all graphs on $[n]$ in such a family.
The order of $d_H(n)$ is known for stars and matchings~\cite{2023AlonCodes}
and, more recently, for every fixed $K_{s,t}$~\cite{2026Bshouty}. For cliques, Gowers~\cite{2009Gowers} asks whether,
for sufficiently large $n$, every family containing a fixed positive
fraction of all graphs on $[n]$ has two members $G\subsetneq G'$ for
which the edges of $G'\setminus G$ form a clique.

To find large $H$-codes, Alon proposed the following coloring problem.
A coloring of the edges of $K_n$ is called \emph{$H$-odd} if each copy of
$H$ contains an odd number of edges of some color. Let $f(n,H)$  be the minimum
number of colors in an \emph{$H$-odd} coloring. For fixed $H$, if $f(n,H)=n^{o(1)}$,
then $d_H(n)\ge n^{-o(1)}$~\cite{2023AlonCodes,2025Versteegen}. We study
the case $H=K_p$ and write $f(n,p)=f(n,K_p)$. When $p\equiv2,3\pmod4$, a single color suffices
since $\binom p2$ is odd. We may therefore assume that $p\equiv0,1\pmod4$.

The classical Erd\H{o}s--Gy\'arf\'as problem~\cite{1997EG} asks for a
coloring of $K_n$ in which each $K_p$ receives at least $q$ colors. Write
$f(n,p,q)$ for the minimum number of colors in such a coloring.
Mubayi~\cite{1998Mubayi43} proved that $f(n,4,3)=n^{o(1)}$. Conlon,
Fox, Lee and Sudakov~\cite{2015PLMSCFLS} showed that $f(n,p,p-1)=n^{o(1)}$
for every fixed $p\ge4$. For other values of $p$ and $q$, see
\cite{2000Mubayi54,2004Mubayi44,2018CPC55,2023CPC6688}. Already on four
vertices, the number of colors does not determine whether a coloring is
$K_4$-odd. Consider a coloring of $K_4$ with three colors in which
disjoint edges have the same color. Each color appears on two edges.
The construction of Cameron and Heath~\cite{2023CPC6688} gives
$f(n,4)=n^{o(1)}$, as noted by Hunter and Mubayi in~\cite{2023AlonCodes}.
Ge, Xu and Zhang~\cite{2023GeXuZhang} proved the same bound for $K_5$,
which was also obtained independently in~\cite{2023Emily}.
Yip~\cite{2026Yip} proved that $f(n,8)\le\exp(O((\log n)^{\frac{2}{3}}))$.
For each $p\in\{4,5\}$, Yip also showed that $\exp(O(\sqrt{\log n}))$
colors are enough even if each copy of $K_p$ must have a color that
appears exactly once. For general $p$, Ge, Xu and Zhang~\cite{2023GeXuZhang} used the
Lov\'asz Local Lemma~\cite{1975Locallemma,2016AlonProb} to prove the
following bound.

\begin{theorem}\label{prop:random}
For every fixed $p\ge4$ with $p\equiv0,1\pmod4$, we have
\[
f(n,p)=O_p\bigl(n^{\frac{4(p-2)}{p(p-1)}}\bigr).
\]
\end{theorem}

The result on generalized Ramsey numbers in~\cite{2022Lina} improves this
bound to $O_p((n^{p-2}/\log n)^{\frac{4}{p(p-1)}})$, as noted
in~\cite{2023Emily}. In both bounds the exponent of $n$ tends to zero
as $p\to\infty$. For each fixed $p$, however, this exponent is positive.
The following theorem gives a subpolynomial upper bound on $f(n,p)$ for every fixed $p\ge 4$.

\begin{theorem}\label{thm:main}
For every fixed integer $p\ge4$, we have
\begin{equation}\label{eq:main}
f(n,p)\le\exp\bigl(O_p((\log n)^{\frac{p-1}{p}})\bigr)=n^{o(1)}.
\end{equation}
\end{theorem}

It also follows that
$d_{K_p}(n)\ge n^{-o(1)}$ for every fixed $p\ge4$. The behavior for
other graphs can be different. Among graphs $H$ on $[t]$ with an even
number of edges, all but an $\exp(-\Omega(t^2))$ fraction have
$f(n,H)\ge n^{\Omega_H(1)}$~\cite{2025Versteegen,2025JanzerYip}.
For $H=K_{s,t}$, lower bounds are given in~\cite{2026OddBipartite,2026DasWu}.
For instance, $f(n,K_{3,16})>n^{\frac{4}{7}}$ for sufficiently large
$n$~\cite{2026DasWu}.

For cliques with an even number of edges, the order of growth of $f(n,p)$
remains open. A $K_p$-odd coloring cannot contain a monochromatic $K_p$,
since its only color would appear on an even number of edges. For bounds
on multicolor Ramsey numbers, see~\cite{2021ADVConlonFerber,2022JCTASawin,2021PAMSWigderson}.
For $p=4$, work on almost monochromatic copies of $K_4$
\cite{2008CPCMubayi,2008SIAMFoxSudakov} gives the lower bound
$f(n,4)=\Omega(\log n)$, as noted in~\cite{2023GeXuZhang}.
The same lower bound $f(n,H)=\Omega(\log n)$ is now known for every fixed
graph $H$ with a positive even number of edges~\cite{2025Versteegen}.

In Section~\ref{sec:construction} we first describe the coloring and
bound the number of colors. Then we show the coloring we construct is \emph{$K_p$-odd} in Theorem~\ref{prop:exclusion}. Theorem~\ref{prop:exclusion} rules out a copy
of $K_p$ in which all color classes have even size,  we call such $K_p$ even-chromatic. We prove it by contradiction. Finally we prove our main result Theorem~\ref{thm:main}.

\section{Proof of the main theorem}\label{sec:construction}

We use a top-down recursion as in Conlon, Fox, Lee and Sudakov~\cite[Section~6.3]{2015PLMSCFLS}.
The color of an edge between two words records their values at the first coordinate where they
differ and the color of their component pair in every coordinate. We also keep track of which
component came from which endpoint, using coordinate signs as in~\cite{2023Emily,2026Yip}.

Fix an integer $m\ge2$. Let $A_0$ be an ordered set of $2^m$ elements and let $c_0$ give every edge on
$A_0$ the same color. For $h\ge1$ let $A_h=A_{h-1}^m$, ordered lexicographically, so
$|A_h|=2^{m^{h+1}}$. For $x\in A_h$, its $j$th coordinate $x_j$ belongs to $A_{h-1}$.
Following a sequence of $s$ coordinate positions gives a component of $x$ in $A_{h-s}$.

For $u,v\in A_h$, put
\[
\widehat c_h(u,v)=
\begin{cases}
\star & \text{if }u=v,\\
(+,c_h(uv)) & \text{if }u<v,\\
(-,c_h(uv)) & \text{if }u>v.
\end{cases}
\]
For $x<y$ in $A_h$ with $h\ge1$, let $i$ be the first coordinate where they differ and define
\begin{equation}\label{eq:coloring}
c_h(xy)=\bigl(i,x_i,y_i,(\widehat c_{h-1}(x_j,y_j))_{j=1}^m\bigr).
\end{equation}
The $j$th signed record is read from $x_j$ to $y_j$, even when $x_j>y_j$. 

Let $t_h$ be the number of colors in $c_h$. The first entry of~\eqref{eq:coloring} has at most $m$
choices, the two values at that coordinate have at most $|A_{h-1}|^2=2^{2m^h}$ choices, and each
signed record has at most $2t_{h-1}+1$ choices. Hence $t_h\le m2^{2m^h}(2t_{h-1}+1)^m$.
Since $t_0=1$ and $2t_{h-1}+1\le3t_{h-1}$, iteration gives
\begin{equation}\label{eq:colors}
t_H\le 2^{2Hm^H}(m3^m)^{\frac{m^H-1}{m-1}}\le 2^{(2H+5)m^H}.
\end{equation}
Indeed, the term $2m^h$ in the base-two logarithm of the recurrence is multiplied by $m^{H-h}$, so
each level contributes $2m^H$. For the second inequality, use $\frac{\log_2 m}{m-1}\le1$ and
$\frac{m}{m-1}\le2$ for $m\ge2$.

\begin{theorem}\label{prop:exclusion}
Let $p\ge4$, $m\ge2$ and $H=p-1$. The coloring $c_H$ is \emph{$K_p$-odd}.
\end{theorem}

\begin{proof}[Proof of Theorem~\ref{prop:exclusion}]
Suppose $V\subseteq A_H$ is the vertex set of an even-chromatic $K_p$. All color classes in the
proof are those of $c_H$ restricted to the edges on $V$. To obtain a contradiction, we shall refine a partition of $V$ until every block is a singleton. At each stage, for every set $T\subseteq V$ of at least two vertices meeting each block at most once, we find a subgraph $F\subseteq K_p$ of whole color classes such that $F[T]$ has an odd number of edges. Once all blocks are singletons, we may take $T=V$, which contradicts to our assumption.

The original color determines the sign at any fixed component. Indeed, for ordered pairs $(x,y)$ and $(x',y')$ in $A_h$ with
$h\ge1$, we have
\begin{equation}\label{eq:components}
\widehat c_h(x,y)=\widehat c_h(x',y')\implies
\widehat c_{h-1}(x_j,y_j)=\widehat c_{h-1}(x'_j,y'_j)
\text{ for every }j\in[m].
\end{equation}
For a positive sign this is part of~\eqref{eq:coloring}. For a negative sign, apply~\eqref{eq:coloring} to the reversed pairs and
then reverse the component pairs. If the record is $\star$, both pairs have equal entries, so every
component record is $\star$. We may therefore iterate ~\eqref{eq:components} along any fixed sequence of coordinates.

Let $P_0=\{V\}$. We refine the partition step by step. Suppose that some part of $P_{k-1}$ contains at least two vertices.
We first take $z(x)=x$ for all $x\in V$. Let $j$ be the smallest index such that
$z(x)_j\ne z(y)_j$ for some $x,y$ in the same part of $P_{k-1}$. By the definition
of $j$, we have $z(x)_i=z(y)_i$ for all $i<j$ whenever $x,y$ belong to the same part.

We now partition $V$ according to the value of $z(x)_j$. Suppose that
$z(x)_1,\ldots,z(x)_{j-1}$ are constant on each part of this partition. In this
case we take $\phi_k(x)=z(x)_j$. Indeed, take a vector from each of two different
parts with the same first $j-1$ values. The two vectors first differ at $j$, so
their color gives the two values at $j$ by~\eqref{eq:coloring}. For
$j=1$ we can always take $\phi_k(x)=z(x)_1$.

Now suppose that two vectors with the same value at $j$ differ at some $i<j$. There
are then more distinct values of $z(x)$ than of $z(x)_j$. On the other hand, there
are at least two values of $z(x)_j$ in some part of $P_{k-1}$ by the definition of
$j$. We leave $P_{k-1}$ fixed, take $z(x)_j\in A_{h-1}$ as the new value of each
$z(x)\in A_h$, and apply the same argument to these values. Initially there are $p$
distinct vectors in $A_{p-1}$. If this operation is needed $p-2$ times, only two distinct vectors occur
among the $z(x)$ in $A_1$. These two vectors differ at $j$. Thus the value at $j$ determines the whole vector, and
we can take $\phi_k(x)=z(x)_j$.

To form $P_k$, we divide each part of $P_{k-1}$ according to the
value of $\phi_k(x)$. At least one part contains two distinct values, so $P_k$ has
more parts than $P_{k-1}$. For the next partition we take $z(x)=x$ for all $x\in V$
as at the beginning. Since $V$ contains $p$ vertices, for some $r\le p-1$ every
part of $P_r$ consists of a single vertex.

For a fixed $k$, write $\phi_k(x)=z(x)_j$ with $z(x)\in A_h$ as above. Let $C,D$
be two distinct parts of the partition of $V$ according to $\phi_k(x)$. Suppose
the first $j-1$ values of $z(x)$ are the same for all $x\in C\cup D$. Take an edge $xy$ between $C$ and $D$ with $x<y$. By symmetry, we
can assume that $x\in C$ and $y\in D$. Since $z(x)$ and $z(y)$ first differ at
$j$, their color gives the two values $\phi_k(x),\phi_k(y)$ by~\eqref{eq:coloring}.
The order of these two values is given by $\widehat c_h(z(x),z(y))$, since
$z(x)<z(y)$ if and only if $\phi_k(x)<\phi_k(y)$. If $x'<y'$ and
$c_H(x'y')=c_H(xy)$, then by~\eqref{eq:components} we have
$\phi_k(x')=\phi_k(x)$ and $\phi_k(y')=\phi_k(y)$. Thus $x'\in C$ and $y'\in D$
for every such edge $x'y'$.

Finally, by~\eqref{eq:components}, the color of $xy$ determines for each $1\le i<k$
whether the pair $(\phi_i(x),\phi_i(y))$ gives the value $\star$. The vertices
$x,y$ belong to the same part of $P_{k-1}$ if and only if $\phi_i(x)=\phi_i(y)$
for all such $i$, that is, if and only if all these values are $\star$. In the
following claim the graph on $V$ consists of whole color classes, and we consider
the number of its edges on a set $T$ containing at most one vertex from each part
of $P_k$.

\begin{claim}\label{clm:partition-parity}
For every $0\le k\le r$ and every $T\subseteq V$ with $|T|\ge2$ meeting each
$P_k$-block at most once, there is a graph $F$ on $V$ that is a union of
original color classes, has an odd number of edges on $T$, and satisfies
the following conditions.
\begin{enumerate}[(i)]
\item Between any two distinct $P_k$-blocks, $F$ contains all edges or none.
\item For some $1\le\ell\le k$ and distinct values $u,v$ of $\phi_\ell$,
every edge of $F$ joins $\phi_\ell^{-1}(u)$ to $\phi_\ell^{-1}(v)$.
\end{enumerate}
\end{claim}

\begin{proof}[Proof of Claim~\ref{clm:partition-parity}]
For $k=0$ there is no such $T$. Fix $k\ge1$ and assume the claim for
$P_{k-1}$. Write $C,D$ for level sets of the new component $\phi_k$ when
needed.

\emph{Case 1. At least two old blocks meet $T$ in an odd number of vertices.}
Choose one representative in $T$ from each such block and apply induction
to the representatives. The resulting graph $F$ has no edges within an old
block by (ii). By (i), any two old blocks joined by $F$ contribute the
product of their numbers of vertices in $T$. This product is odd exactly
when both blocks have representatives. Thus the number of edges of $F[T]$
has the same parity as the number of $F$-edges among the representatives.
Since the new blocks refine the old ones and there were no edges within an
old block, $F$ still satisfies (i), and the same $\ell,u,v$ give (ii).

We may now assume at most one old block meets $T$ in an odd number of
vertices.

\emph{Case 2. Each level set of $\phi_k$ meets $T$ at most once.}
Some old block contains two vertices of $T$, since otherwise every vertex
of $T$ would occupy a different odd block. Let $C,D$ be the level sets
of these two vertices. They are distinct because $T$ meets each new block
at most once, and their prefixes agree because the vertices lie in one old
block. Take $F$ to consist of all edges between $C,D$ whose endpoints are
in the same old block. Both conditions on an edge are constant within an
original color class by the observations above. Exactly one edge of $F$ lies
on $T$. Membership in the two level sets and in each old block is constant
on each new block, giving (i), and (ii) holds with $\ell=k$.

\emph{Case 3. Some level set $C$ of $\phi_k$ contains at least two vertices
of $T$.} Since $T\cap C$ meets each old block at most once, induction gives
a graph $F$ with an odd number of edges on $T\cap C$. By (ii), its edges
join two disjoint unions of old blocks, say $L=\phi_\ell^{-1}(u)$ and
$R=\phi_\ell^{-1}(v)$ for $\ell<k$. At most one old block meets $T$ in an
odd number of vertices. Interchange the two sides if necessary so that
every old block in $R$ meets $T$ in an even number of vertices.

We seek a level set $D\ne C$ with the same prefix as $C$ for which an odd
number of edges of $F[T]$ join $L\cap C$ to $R\cap D$. For each
$x\in T\cap L\cap C$, count its $F$-edges to vertices of $T\cap R$ having
this prefix. The prefix is constant on each old block, so by (i) a block
$B\subseteq R$ with the required prefix contributes either $0$ or $|T\cap B|$
edges. Both numbers are even. Summing over $x$ therefore gives an even
count. Grouping the same edges by the level set of their endpoint in $R$,
the term for $C$ is exactly the number of edges of $F[T\cap C]$, which
is odd. Some other term, for a level set $D$ with the same prefix, must
also be odd.

Let $F'$ consist of the edges of $F$ between $L\cap C$ and $R\cap D$.
Take an original color class of $F$ meeting $F'$. All its edges join $L$
to $R$, and the sign at the component selected by $\phi_\ell$ specifies
which side contains the smaller original endpoint. Since $C,D$ have the
same prefix, the signed record at the successful choice for $\phi_k$
likewise specifies which of $C,D$ contains that endpoint. These two
assignments agree with the assignments on the edge in $F'$. Consequently
the entire class lies in $F'$. Both sides are unions of new blocks, and no
old block meets both sides. Thus (i) for $F$ gives (i) for $F'$. Condition
(ii) holds with $\ell=k$, and $F'[T]$ has odd size by the choice of $D$.
\end{proof}

Since $P_r$ consists of singletons, we can apply Claim~\ref{clm:partition-parity}
to $T=V$. It gives a union of original color classes with an odd number of
edges. Each of those classes has even size by the assumption on $V$, a
contradiction.
\end{proof}

\begin{proof}[Proof of Theorem~\ref{thm:main}]
For $n\ge2$, take $H=p-1$ and $m=\max\{2,\lceil(\log_2 n)^{\frac{1}{p}}\rceil\}$.
Then $|A_H|=2^{m^p}\ge n$ and $m\le 2(\log_2 n)^{\frac{1}{p}}$.
Restrict $c_H$ to any $n$ vertices. By Theorem~\ref{prop:exclusion} this
is a $K_p$-odd coloring, and~\eqref{eq:colors} bounds its number of colors
by $\exp\bigl(O_p((\log n)^{\frac{p-1}{p}})\bigr)$.
\end{proof}

\section*{Declaration of generative AI and AI-assisted technologies in the manuscript preparation process}

ChatGPT (OpenAI) was used to assist with English-language editing and to improve the clarity, readability, and organization of the manuscript. The author reviewed and revised the AI-assisted text as appropriate and assumes full responsibility for the accuracy and integrity of the entire manuscript.

\bibliographystyle{abbrv}
\bibliography{AlonEG-2}
\end{document}